\documentclass{article}

\usepackage[english]{babel}
\usepackage{amssymb}
\usepackage{amsthm}
\usepackage{mathtools}

\newtheorem{theorem}{Theorem}

\newtheorem{corollary}{Corollary}

\newtheorem{lemma}{Lemma}

\newcommand{\beq}{\begin{equation}}
\newcommand{\eeq}{\end{equation}}
\newcommand{\score}{\rho}
\newcommand{\test}{\phi}
\newcommand{\RR}{\mathbb{R}}
\newcommand{\NN}{\mathbb{N}}
\newcommand{\EE}{\mathbb{E}}

\usepackage[letterpaper,top=2cm,bottom=2cm,left=3cm,right=3cm,marginparwidth=1.75cm]{geometry}

\usepackage{amsmath}
\usepackage{graphicx}
\usepackage[colorlinks=true, allcolors=blue]{hyperref}

\title{Wasserstein rates in the multivariate martingale central limit theorem}
\author{Thomas Bonis \footnote{Université Gustave Eiffel, Université Paris-Est Cr\'eteil, CNRS, LAMA UMR8050, F-77447 Marne-La-Vall\'ee, France}}
\begin{document}
\maketitle

\begin{abstract}
We provide rates of convergence in $p$-Wasserstein distances, for any $p \geq 1$, in the multivariate martingale central limit theorem. By comparison with known results in the independent case, the bound we derive allows for optimal (up to logarithmic terms) dependency on the moments of the increments. Moreover, our bound involves concentration terms for the partial covariances of the martingale around their (conditional) expectations. These terms generalize and improve on similar terms appearing in known bounds in the univariate setting for the $1$-Wasserstein distance.
\end{abstract}

\section{Introduction}
\label{sec:introduction}
Let $(\xi_i)_{1 \leq i \leq n}$ be a $d$-dimensional square-integrable martingale difference sequence, $(X_k)_{k \in \{0, \dots, n\}}$ be the corresponding martingale and $(\mathcal{F}_i)_{0 \leq i \leq n}$ be its associated natural filtration. In the univariate setting, if $\EE[X_n^2] = \Sigma_0 > 0$ and
\begin{equation}
\label{eq:Condition1}
\forall \epsilon > 0, \lim\limits_{n \rightarrow \infty} \Sigma_0^{-1} \sum_{i=1}^n \EE\left[|\xi_i|^2 1_{|\xi_i|^2 \geq \epsilon \Sigma_0 }\right] = 0 
\end{equation}
along with
\begin{equation}
\label{eq:Condition2}
\lim\limits_{n \rightarrow \infty} \Sigma_0^{-1} \sum_{i=1}^n \EE\left[\xi_i^2 \mid \mathcal{F}_{i-1}\right] = 1,
\end{equation}
where the second convergence occurs in probability, hold then the central limit theorem (CLT) holds and the distribution of $\Sigma_0^{-1/2} X_n$ converges to the standard normal distribution \cite{Helland1982}. 

One may then be interested in quantifying this convergence result for a given metric between probability measures. Here, we consider the Wasserstein distance of order $p \geq 1$, defined between any two probability measures $\mu$ and $\nu$ with finite moments of order $p$ by
\[
W_p(\mu, \nu) = \left(\inf_\pi \int \|x-y\|^p d\pi(x,y) \right)^{1/p},
\]
where the infimum is taken over all probability measures $\pi$ with marginals $\mu$ and $\nu$ and $\|\cdot\|$ is the Euclidean norm. By extension, if $X$ and $Y$ are two random vectors with laws $\mu$ and $\nu$, we write   
\[
W_p(X,Y) = W_p(\mu,\nu).
\]
When the $(\xi_i)_{1 \leq i \leq n}$ are independent with finite moments of order $p+2$, optimal rates were obtained in the one-dimensional setting \cite{Bobkov, Rio} and in the multivariate setting \cite{Bonis}. In particular, in the i.i.d. setting with $\Sigma_0 = n I_d$, there exists a constant $C_p > 0$ such that 
\[
W_p\left(\frac{X_n}{\sqrt{n}}, Z\right) \leq   \frac{C \EE[\|\xi_1\|^{p+2}]^{1/p}}{\sqrt{n}},
\]
where $Z \sim \mathcal{N}(0,I_d)$. In one dimension, the $\frac{1}{\sqrt{n}}$ rate and its dependence on the moment of order $p+2$ are sharp in general \cite{Rio2011, Bobkov}. This bound provides a quantification of the condition \eqref{eq:Condition1}, which is the only requirement in the i.i.d. setting for the CLT to hold. We should thus expect similar terms to appear in a Wasserstein bound in the martingale setting. For instance (see, e.g., Corollary 2.1 \cite{Merlevede}), whenever $\Sigma_0 = n I_d$ with identically distributed increments, these increments need finite moment of order at least $3$ to obtain
\[
W_1\left(\frac{X_n}{\sqrt{n}}, Z\right) = \mathcal{O}\left( \frac{\log(n) \EE[\|\xi_1\|^3]}{\sqrt{n}} \right).
\]
On the other hand, current bounds for $p > 1$ \cite{fang2026}, require a finite moment of order $3p$ to achieve a similar rate. By analogy with the independent case, we would expect this rate to be reachable with finite moments of order $p+2$ only.

Moreover, one should also expect additional terms quantifying the second condition \eqref{eq:Condition2} required for the CLT to hold. One of the sharpest example of such a quantity appears in Corollary 2.1 \cite{Merlevede} which deals with the $p=1, d=1$ case. In order to better describe this term, let us introduce the partial covariances 
\[
\forall i \in \{0, \dots, n-1\}, \Sigma_i = \EE\left[\sum_{j=i+1}^n \xi_j \xi_j^T \mid \mathcal{F}_i\right].
\]
The quantity involved is then
\begin{equation}
\label{eq:Florence}
M'_1 = \inf_{a > 0} a +   \sum_{i=1}^{n-1} \inf_{r \in [0,1]}  \frac{1}{(\EE[\Sigma_i] + a^2)^{(1+r)/2}} \left\| \left(|\xi_i|^r + \|\xi_i\|^r_2 \right) \left|\Sigma_i - \EE[\Sigma_i]  \right| \right\|_1,
\end{equation}
where $\|\cdot\|_q$ denotes the $L_q$ norm. Such a quantity thus controls the deviations of the partial covariances from their expected value. 

Let us see how we can improve on these results. Let $p \geq 1$ and, for $i \in \{1, \dots, n-1\}$, let 
\[
\Sigma^{-}_i = \EE\left[\Sigma_i \mid \mathcal{F}_{i-1} \right].
\]
We also define the following normalized martingale increment 
\[
\hat{\xi}_i = (\Sigma_i^{-})^{-1/2} \xi_i
\]
along with the normalized covariance increment
\[
\Delta \Sigma_i = (\Sigma^{-}_i)^{-1/2}(\Sigma_i - \Sigma^{-}_i)(\Sigma^{-}_i)^{-1/2}.
\]
We then define 
\begin{itemize}
\item $L_p = \begin{cases}
    \EE\left[\max_{i \in \{1, \dots, n-1\}} \|\xi_i\|^p 1_{\|\hat{\xi}_i\|^2 > \frac{1}{p}}\right]^{1/p} \text{ if $p > 2$} \\
    \left(\sum_{i=1}^{n-1} \EE\left[\|\xi_i\|^{p} 1_{\|\hat{\xi}_i\|^2 > \frac{1}{p}} \right] \right)^{1/p} \text{if $1 \leq p \leq 2$}
    \end{cases} \leq \left(\sum_{i=1}^{n-1} \EE\left[\|\xi_i\|^{p} 1_{\|\hat{\xi}_i\|^2 > \frac{1}{p}} \right] \right)^{1/p}$;
\item $L'_p = \left\|\left(\sum_{i=1}^{n-1} \EE[\|\xi_i\|^2  1_{\|\hat{\xi}_i\|^2 > \frac{1}{p}} \mid \mathcal{F}_{i-1}]\right)^{1/2} \right\|_p$;
\item $N_p =  \sum_{i=1}^{n-1} \inf_{r \in [0,1]} p^{r/2}  \left\| \left\|(\Sigma^{-}_i)^{1/2}\right\|_{op}\EE\left[ \hat{\xi}_i \hat{\xi}_i^T (\|\hat{\xi}_i\|^r + \EE[\|\hat{\xi}_i\|^{rp}\mid \mathcal{F}_{i-1}]^{1/p}) \mid \mathcal{F}_{i-1}\right]\right\|_p$;
\item $M_{p} =   \sum_{i=1}^{n-1} \inf_{r \in [0,1]} p^{r/2} \left\| \left\|(\Sigma^{-}_i)^{1/2}\right\|_{op}  \|\Delta \Sigma_i  \|  \left(\|\hat{\xi}_i\|^r + \EE[\|\hat{\xi}_i\|^{rp}\mid \mathcal{F}_{i-1}]^{1/p} \right) \right\|_p $;
\item $O_p = \sum_{i=1}^{n-1}  \inf_{r \in [0,1]} p^{r} \left\| \|(\Sigma_{i}^{-})^{1/2}\|_{op} \|\Delta \Sigma_{i}\|^{1+r} \right\|_{p}$ ;
\item $E_p = \|\xi_n\|_p + \sqrt{p} \|\Sigma_{n-1}^{1/2}\|_{p}$.
\end{itemize}
We are now ready to state our main result. 
\begin{theorem}
\label{thm:main}
There exists a universal positive constant $C$ such that, if $\Sigma_{n-1}^{-}$ is almost surely positive definite, then  
\[
W_p(X_n, \Sigma_0^{1/2} Z) \leq C \sqrt{p} \left( \sqrt{p} L_p +   L'_p  1_{p > 2} + N_p + M_p  + O_p \right) +  C E_p.
\]
\end{theorem}
Let us discuss the various quantities involved. Provided the increments all have similar magnitudes, the term $E_p$ should not be the dominant one. The terms $L_p$ and $L'_p$ are similar to standard tail quantities appearing in the i.i.d. case (see e.g. \cite{Bonis, Bonis2}) and quantify condition \eqref{eq:Condition1}. The $N_p$ term is also a moment quantity but specific to the martingale case. Finally, the last two terms $M_p$ and $O_p$ quantify condition \eqref{eq:Condition2}. To illustrate the usual behavior of $L_p, L'_p$ and $N_p$, let us consider the specific case of martingales with deterministic partial covariances so that $O_p = M_p = 0$. 
\begin{corollary}
\label{cor:main}
Let $n \geq 2$. If $\EE[\xi_i \xi_i^T \mid \mathcal{F}_{i-1}] = I_d$ almost surely for all $i \in \{1, \dots, n\}$, then there exists $C > 0$ such that 
\begin{multline*}
W_p \left(\frac{X_n}{\sqrt{n}}, Z\right)  \leq \frac{C p}{\sqrt{n}} \left(  \log(n)^{1/p} \max_{i \in \{1 ,\dots, n\}} \EE[\|\xi_i\|^{p+2}]^{1/p} +  1_{p > 2} \sqrt{\log(n)} \max_{i \in \{1 ,\dots, n\}} \left\|\EE[\|\xi_i\|^{4} \mid \mathcal{F}_{i-1}]^{1/2}\right\|_p  \right)\\
+ \frac{C p \log(n)}{\sqrt{n}} \max_{i \in \{1 ,\dots, n\}} \left( \left\|\EE[\xi_i \xi_i^T  \|\xi_i\| \mid \mathcal{F}_{i-1}]\right\|_p + \sqrt{d} \|\xi_i\|_p \right).
\end{multline*}
\end{corollary}
As we can see, our bound can reach the rate $\mathcal{O}\left(\frac{\log(n)}{\sqrt{n}}\right)$ whenever the martingale increments admit finite moments of order $p+2$, together with suitable conditional moment bounds. Let us now discuss the $O_p$ and $M_p$ terms which quantify \eqref{eq:Condition2}. First, for $p=1$, the term $M_p$ is similar to $M'_1$ defined in  \eqref{eq:Florence}. In fact, it can be sharper as it controls the deviations of $\Sigma_i$ with respect to its conditional expectation $\EE[\Sigma_i \mid \mathcal{F}_{i-1}]$ instead of its unconditional expectation $\EE[\Sigma_i]$. We highlight the impact of such a difference through an example in Section~\ref{sec:example}. The term $O_p$, however, does not appear in the $W_1$ bound obtained in \cite{Merlevede}. One may thus wonder if this term is necessary or simply an artifact of the proof. In Section~\ref{sec:example}, we provide an example of a martingale showing that this $O_p$ term is in fact necessary. 

The paper is organized as follows. In Section~\ref{sec:notations} we introduce or recall the notation used throughout the paper. In Section~\ref{sec:mainproof}, we prove Theorem~\ref{thm:main} after providing a sketch of its proof. Section~\ref{sec:example} is then dedicated to the example emphasizing the necessity of the $O_p$ term. In Section~\ref{sec:singlestep}, we prove a lemma bounding the Wasserstein distance between the law of a random vector smoothed by a Gaussian and a Gaussian measure. This lemma is central to our proof and may also be of independent interest. Finally, Section~\ref{sec:lemmas} contains the proof of Corollary~\ref{cor:main} as well as auxiliary results used throughout the paper. \\

\textbf{Statement of AI use.}
In addition to
assisting with proofreading, GPT-6 Astra provided the example discussed in Section~\ref{sec:example} and Lemma~\ref{lem:PhiBound}.

\section{Notation}
\label{sec:notations}
For $p \geq 1$, let $\eta_p = \max(1, p-1)$. Let $d$ be a positive integer. 
For any $k \in \NN$, let $(\RR^d)^{\otimes k}$ be the set of $k$-tensors  $(x_j)_{j \in \{1,\dots,d\}^k} \in \RR^{d^k}$.
For $x \in (\RR^{d})^{\otimes k}$ and $y \in \RR^d$, we denote by $x \otimes y$ the element of $(\RR^d)^{\otimes k+1}$ such that 
\[
\forall j \in \{1,\dots,d\}^{k+1}, (x \otimes y)_{j} = x_{j_1, \dots j_k} y_{j_{k+1}}
\]
and we denote by $y^{\otimes k}$ the element of $(\RR^d)^{\otimes k}$ such that 
\[
\forall j \in \{1,\dots,d\}^k, (y^{\otimes k})_{j} = \prod_{i=1}^k y_{j_i}.
\]
For any $x \in (\RR^d)^{\otimes k}$, we denote by $\|x\|$ the Hilbert-Schmidt norm of $x$, defined by
\[
\|x\|^2 = \sum_{j \in \{1, \dots, d\}^k} x_j^2,
\]
while for matrices (or $2$-tensors), the norm $\|.\|_{op}$ denotes the operator norm. 
Furthermore, for any $x \in (\RR^d)^{\otimes (k+1)}$ and $y  \in (\RR^d)^{\otimes k}$, let $xy$ be the vector defined by  
\[
\forall i \in \{1,\dots,d\}, (xy)_i = \sum_{j \in \{1, \dots, d\}^k} x_{i,j} y_j. 
\]
 For any $k \in \NN$, any function $\test$ with partial derivatives of order $k$ and any $x \in \RR^d$, we denote by $\nabla^k \test (x)\in (\RR^{d})^{\otimes k}$ the $k$-th gradient of $\test$ at $x$:
\[
\forall j \in \{1,\dots,d\}^k, (\nabla^k \test (x))_j = \frac{\partial^k \test}{\partial x_{j_1} \dots \partial x_{j_k} }(x).
\]
For any random tensor $X \in (\RR^d)^{\otimes k}$ and any $q \geq 0$, we denote by $\|X\|_q$ the $L_q$-norm of $X$, that is 
\[
\|X\|_q \coloneqq \EE[\|X\|^q]^{1/q}.
\]
We also denote by $\EE_{X}$ the integration over $X$. Furthermore, for any $i \in \{0, 1, \dots, n\}$, let 
\[
\|X\|_{q,i} = \EE[\|X\|^q \mid \mathcal{F}_i]^{1/q}
\]
be the conditional $q$-norm with respect to $\mathcal{F}_i$.

We recall the following definitions, already introduced in Section~\ref{sec:introduction}. For any $i \in \{0, \dots, n-1\}$, let  
\[
\Sigma_i = \EE\left[\sum_{j=i+1}^n \xi_j^{\otimes 2} \mid \mathcal{F}_i\right] 
\]
and, for $i \in \{1, \dots, n-1\}$, let 
\[
\Sigma^{-}_i = \EE\left[\Sigma_i \mid \mathcal{F}_{i-1} \right].
\]
We also define the following normalized martingale increment 
\[
\hat{\xi}_i = (\Sigma_i^{-})^{-1/2} \xi_i
\]
along with the normalized covariance increment
\[
\Delta \Sigma_i = (\Sigma^{-}_i)^{-1/2}(\Sigma_i - \Sigma^{-}_i)(\Sigma^{-}_i)^{-1/2}.
\]
Finally, throughout this paper, we denote by $C$ a generic positive constant. 

\section{Proof of Theorem~\ref{thm:main}}
\label{sec:mainproof}

As in \cite{fang2026}, the bound is obtained by an argument similar to Lindeberg's method. More precisely, we start by replacing $\xi_n$ by $\Sigma_{n-1}^{1/2} Z$, where $Z$ is a Gaussian random vector independent of the martingale; the corresponding cost is controlled by $E_p$. We then recursively replace $\xi_i + \Sigma_{i}^{1/2} Z$ by $\Sigma_{i-1}^{1/2} Z$. The associated costs are controlled by Lemma~\ref{lem:singlestep}, which bounds the $p$-Wasserstein distance between the law of a random vector $X$ smoothed by a Gaussian random vector whose covariance may depend on $X$ and a Gaussian law. This result is similar to Proposition 2.1 \cite{fang2026} and is also obtained through a diffusion interpolation scheme as introduced in \cite{Ledoux2015} except that it only involves moments of order $\min(3,p)$ of $X$ instead of $3p$ and allows the covariance of the Gaussian smoother to depend on $X$. However, it requires $X$ to be almost surely bounded. Thus, to apply this result to our martingale difference sequence, we first need to clip it so that all the normalized increments are bounded. The Wasserstein distance between the  clipped and the original martingale sums then yields the terms $L_p$ and $L'_p$. We also clip the covariances $\Sigma_i$ so that the clipped version is not too far from $\Sigma_i^{-}$ and apply Lemma~\ref{lem:singlestep}, yielding the terms $O_p, M_p$ and $N_p$ and completing the proof.

\subsection{Clipping}

We start by clipping the increments. Let $M = \frac{1}{p}$ be a positive constant and, for $i \in \{1, \dots, n-1\}$, let 
\[
\tilde{\xi}_i = \xi_i 1_{\|\hat{\xi}_i\|^2 \leq M}  - \EE[\xi_i 1_{\|\hat{\xi}_i\|^2 \leq M} \mid \mathcal{F}_{i-1}]
\]
and
\[
\tilde{\xi}_n = \xi_n
\]
along with the clipped martingale $(\tilde{X}_k)_{k \in \{0, \dots, n\}}$ defined for all $k \in \{0, \dots, n\}$ by 
\[
\tilde{X}_k = \sum_{i=1}^k \tilde{\xi}_i.
\]
Let us control the Wasserstein distance between $X_n$ and its clipped version $\tilde{X}_n$. Suppose $p > 2$. Since $(\tilde{X}_k - X_k)_{k \in \{0,\dots,n\}}$ is itself a martingale, we can use Rosenthal's inequality (see Theorem 4.1 \cite{Rosenthal}) to obtain 
\begin{align*}
W_p(\tilde{X}_n, X_n) & \leq C \sqrt{p} \left\|\left(\sum_{i=1}^n \EE[\|\xi_i - \tilde{\xi}_i\|^2 \mid \mathcal{F}_{i-1}]\right)^{1/2}\right\|_p + C p \EE\left[\max_{i \in \{1, \dots, n\}} \|\xi_i - \tilde{\xi}_i\|^p\right]^{1/p} \\
& \leq 2C\sqrt{p} \left\|\left(\sum_{i=1}^{n-1} \EE[\|\xi_i 1_{\|\hat{\xi}_i\|^2 > M} \|^2 \mid \mathcal{F}_{i-1}]\right)^{1/2}\right\|_p + 2Cp \EE\left[\max_{i \in \{1, \dots, n-1\}} \|\xi_i 1_{\|\hat{\xi}_i\|^2 > M} \|^p\right]^{1/p} \\
& \leq 2C\sqrt{p} L'_p + 2Cp L_p.
\end{align*}
Similarly, whenever $p \in (1,2]$, using the von Bahr-Esseen inequality (see e.g. Theorem 3.1 \cite{vonBahrEsseen}) yields 
\[
W_p(\tilde{X}_n, X_n) \leq C L_p.
\]
Finally, if $p = 1$, using a triangle inequality gives a similar bound.

\subsection{Lindeberg's method}
Let us introduce the following clipped covariances: take $L = \frac{1}{10 \eta_p}$ and let $\tilde{\Sigma}_0 = \Sigma_0$ while, for any ,   along with 
\[
i \in \{0, \dots, n-1\}, \tilde{\Sigma}_i = \begin{cases}
\Sigma_0 \text{ if $i = 0$} \\
\Sigma_i^{-} + (\Sigma_i - \Sigma_i^{-})1_{\|\Delta \Sigma_i\| \leq L} - \EE[(\Sigma_i - \Sigma_i^{-})1_{\|\Delta \Sigma_i\| \leq L} \mid \mathcal{F}_{i-1}] \text{ otherwise}
\end{cases} 
\]
so that 
\[
\EE[\tilde{\Sigma}_i \mid \mathcal{F}_{i-1}] = \Sigma_i^{-}
\]
and 
\begin{equation}
\label{eq:covarianceCut}
(\Sigma^{-}_i)^{-1/2}(\tilde{\Sigma}_i - \Sigma^{-}_i)(\Sigma^{-}_i)^{-1/2} = \Delta \Sigma_i 1_{\|\Delta \Sigma_i\| \leq L} - \EE[\Delta \Sigma_i 1_{\|\Delta \Sigma_i\| \leq L} \mid \mathcal{F}_{i-1}] \geq - 2 L I_d.
\end{equation}
Therefore, since $L \leq \frac{1}{4}$, 
\begin{equation}
\label{eq:covarianceBound}
\tilde{\Sigma}_i \geq (1 - 2 L) \Sigma_i^{-} \geq \frac{1}{2} \Sigma_i^{-}.
\end{equation}

Let $Z \sim \mathcal{N}(0,I_d)$ be independent of $(X_k)_{k \in \{1, \dots, n\}}$. We bound $W_p(\tilde{X}_n, \Sigma_0^{1/2} Z)$ through Lindeberg's method by replacing each martingale increment by a Gaussian random vector. By the triangle inequality, 
\begin{align*}
W_p(\tilde{X}_n, \Sigma_0^{1/2} Z) & = W_p(\tilde{X}_n, \tilde{\Sigma}_0^{1/2} Z) \\
& \leq \sum_{i=1}^{n-1} \left(W_p(\tilde{X}_i + \tilde{\Sigma}_i^{1/2} Z, \tilde{X}_{i-1}+ \tilde{\Sigma}_{i-1}^{1/2} Z ) \right) 
+ W_p(\tilde{X}_n, \tilde{X}_{n-1} + \tilde{\Sigma}_{n-1}^{1/2} Z)
\end{align*}
and
\[
W_p(\tilde{X}_n, \Sigma_0^{1/2} Z) \leq \sum_{i=1}^{n-1} \left( W_{p,i-1}(\tilde{\xi}_i + \tilde{\Sigma}_i^{1/2} Z, \tilde{\Sigma}_{i-1}^{1/2} Z ) \right) 
+ W_{p, n-1}(\xi_n, \tilde{\Sigma}_{n-1}^{1/2} Z),
\]
where $W_{p,i-1}$ is the conditional Wasserstein distance between two random vectors $A$ and $B$ defined by 
\[
W_{p,i-1}(A,B) = \EE[W_p(A_{i-1},B_{i-1})^p]^{1/p},
\]
where $A_{i-1}$ and $B_{i-1}$ denote the conditional laws of $A$ and $B$ given $\mathcal{F}_{i-1}$. 

\subsection{Dealing with clipped covariances}
For $i \in \{1, \dots, n-1\}$ let 
\[
\hat{\Sigma}_{i-1} = \Sigma_{i}^{-} +\EE[ \tilde{\xi}_i^{\otimes 2} \mid \mathcal{F}_{i-1}]
\]
so that, using the triangle inequality once more, 
\begin{multline*}
W_p(\tilde{X}_n, \Sigma_0^{1/2} Z) \leq \sum_{i=1}^{n-1} \left(W_{p,i-1}(\tilde{\xi}_i + \tilde{\Sigma}_i^{1/2} Z, \hat{\Sigma}_{i-1}^{1/2} Z ) + W_{p,i-1}(\tilde{\Sigma}_{i-1}^{1/2} Z, \Sigma_{i-1}^{1/2} Z) + W_{p,i-1}(\Sigma_{i-1}^{1/2} Z, \hat{\Sigma}_{i-1}^{1/2} Z)\right) \\
+ W_{p,n-1}(\xi_n, \Sigma_{n-1}^{1/2} Z) + W_{p, n-1}(\tilde{\Sigma}_{n-1}^{1/2} Z, \Sigma_{n-1}^{1/2} Z).
\end{multline*}
First, using a trivial bound, we have 
\[
W_{p,n-1}(\xi_n, \Sigma_{n-1}^{1/2} Z) \leq E_p. 
\]
On the other hand, we have
\[
\EE[\tilde{\xi}_i^{\otimes 2} \mid \mathcal{F}_{i-1}] = \EE[\xi_i^{\otimes 2} 1_{\|\hat{\xi}_i\|^2 \leq M}\mid \mathcal{F}_{i-1}] - 
\EE[\xi_i 1_{\|\hat{\xi}_i\|^2 \leq M} \mid \mathcal{F}_{i-1}]^{\otimes 2}
\]
so that 
\[
\Sigma_{i-1} - \hat{\Sigma}_{i-1} = \EE[\xi_i^{\otimes 2} 1_{\|\hat{\xi}_i \|^2 > M}\mid \mathcal{F}_{i-1}] + \EE[\xi_i 1_{\|\hat{\xi}_i\|^2 \leq M} \mid \mathcal{F}_{i-1}]^{\otimes 2}
\]
and, since $\EE[\xi_i \mid \mathcal{F}_{i-1}] = 0$, using the Cauchy-Schwarz inequality gives 
\begin{align*}
\Sigma_{i-1} - \hat{\Sigma}_{i-1} & = \EE[\xi_i^{\otimes 2} 1_{\|\hat{\xi}_i \|^2 > M}\mid \mathcal{F}_{i-1}] + \EE[\xi_i 1_{\|\hat{\xi}_i\|^2 > M} \mid \mathcal{F}_{i-1}]^{\otimes 2} \\
& \leq 2 \EE[\xi_i^{\otimes 2} 1_{\|\hat{\xi}_i \|^2 > M}\mid \mathcal{F}_{i-1}].
\end{align*}
Therefore, since $\Sigma_{i-1} \geq \Sigma_{i}^{-}$, applying Lemma~\ref{lem:Wpgauss} yields 
\begin{align*}
W_{p,i-1}(\Sigma_{i-1}^{1/2} Z, \hat{\Sigma}_{i-1}^{1/2} Z) & \leq C\sqrt{\eta_p} \left\| \|(\Sigma_{i}^{-})^{1/2}\|_{op} \| \EE\left[\hat{\xi}_i^{\otimes 2} 1_{\|\hat{\xi}_i\|^2 > M} \mid \mathcal{F}_{i-1}\right]\right\|_p \\
& \leq C \sqrt{\eta_p}  \left\| \|(\Sigma_{i}^{-})^{1/2}\|_{op}\EE\left[\hat{\xi}_i^{\otimes 2} 1_{\|\hat{\xi}_i\|^2 > M} \mid \mathcal{F}_{i-1}\right]\right\|_p \\
& \leq C \inf_{r \in [0,1]} \sqrt{\frac{\eta_p}{M^r}}  \left\| \|(\Sigma_{i}^{-})^{1/2}\|_{op} \EE\left[\hat{\xi}_i^{\otimes 2} \|\hat{\xi}_i\|^r \mid \mathcal{F}_{i-1} \right]\right\|_p
\end{align*}
and since $M = \frac{1}{p}$,
\[
\sum_{i=1}^{n-1} W_{p,i-1}(\Sigma_{i-1}^{1/2} Z, \hat{\Sigma}_{i-1}^{1/2} Z) \leq C\sqrt{p} N_p.
\]
Similarly, since $\tilde{\Sigma}_{i}$ is larger than $\frac{1}{2} \Sigma_i^{-}$, applying Lemma~\ref{lem:Wpgauss} yields 
\begin{align*}
W_{p, i}(\tilde{\Sigma}_{i}^{1/2} Z, \Sigma_i^{1/2} Z) & \leq C \sqrt{\eta_p} \left\|\|(\Sigma_{i}^{-})^{1/2}\|_{op} \|\Delta \Sigma_{i}  1_{\|\Delta \Sigma_i\| > L}\|\right\|_p \\
& \leq C \frac{\sqrt{\eta_p}}{L^r} \left\| \|(\Sigma_{i}^{-})^{1/2}\|_{op} \|\Delta \Sigma_{i}\|^{1+r} \right\|_{p}
\end{align*}
and, since $L = \frac{1}{10 \eta_p}$,
\[
\sum_{i=1}^{n} W_{p,i-1}(\tilde{\Sigma}_{i-1}^{1/2} Z, \Sigma_{i-1}^{1/2} Z) \leq C\sqrt{\eta_p} O_p.
\]

\subsection{Cost of replacing the martingale increments with Gaussian increments}
We are thus left with bounding $W_{p,i-1} (\tilde{\xi}_i + \tilde{\Sigma}_i^{1/2} Z, \hat{\Sigma}_{i-1}^{1/2} Z )$.
By Equation~(\ref{eq:covarianceBound}),  we have $\tilde{\Sigma}_{i} \geq \bar{\Sigma}_Z = (1-2 L) \Sigma_i^{-} \geq \frac{1}{2} \Sigma_i^{-}$. Thus, thanks to Equations~(\ref{eq:covarianceCut}) and the choice $L = \frac{1}{10 \eta_p}$, we have 
\[
\eta_p \|\bar{\Sigma}_Z^{-1/2}(\tilde{\Sigma}_i - \EE[\tilde{\Sigma}_i \mid \mathcal{F}_{i-1}]) \bar{\Sigma}_Z^{-1/2} \| \leq \frac{2 \eta_p L}{1 - 2 L} \leq \frac{1}{4}.
\]
Furthermore, by definition of $\tilde{\xi}_i$, $\|\bar{\Sigma}_Z^{-1/2} \tilde{\xi}_i\| \leq 2 \sqrt{2} M$. Therefore, we can apply Lemma~\ref{lem:singlestep} conditionnaly on $\mathcal{F}_{i-1}$ to obtain
\[
\sum_{i=1}^{n-1} W_{p,i-1} (\tilde{\xi}_i + \tilde{\Sigma}_i^{1/2} Z, \hat{\Sigma}_{i-1}^{1/2} Z ) \leq C \sqrt{p}  \left( N_p + M_p + O_p \right).
\]

\section{A martingale example}
\label{sec:example}
Let $R$ be Rademacher random variable and $Z_2, \dots, Z_n$ be independent standard normal random variables independent of $R$. For $0 < \theta < 1$,  we can define real-valued martingale increments $(\xi_i)_{1 \leq i \leq n}$ by taking 
\[
\xi_i = \begin{cases}
    \frac{R}{\sqrt{n}} \text{ if $i=1$} \\
    \frac{\sqrt{1 + \theta R}}{\sqrt{n}} Z_i \text{ otherwise}
\end{cases}.
\]
We then have 
\[
X_n = \sum_{i=1}^n \xi_i = \frac{R}{\sqrt{n}} + \frac{\sqrt{(n-1)(1 + \theta R)}}{\sqrt{n}} Z,
\]
where $Z \sim \mathcal{N}(0,1)$ is independent of $R$.
\begin{lemma}
\label{lem:W1bound}
    In the previous setting, 
    \[
    W_1(X_n, Z) \geq \sqrt{\frac{2}{\pi}} \frac{\theta^2}{8} - \frac{1}{\sqrt{n}}.
    \]
\end{lemma}

\begin{proof}
By the dual definition of the Wasserstein distance (see Remark 6.4 \cite{Villani}), 
\[
W_1(X_n, Z) = \sup_{\phi} \EE[\phi(Z)] - \EE[\phi(X_n)],
\]
where the supremum is taken over all $1$-Lipschitz functions. Taking $\phi : x \rightarrow |x|$ thus yields 
\[
W_1(X_n, Z) \geq \EE[|Z|] - \EE[|X_n|].
\]
We then have $\EE[|Z|] = \sqrt{\frac{2}{\pi}}$ and 
\begin{align*}
\EE[|X_n|] & \leq \frac{1}{\sqrt{n}} + \sqrt{\frac{n-1}{n}} \EE[ \sqrt{1+\theta R}|Z| ] \\
& \leq \frac{1}{\sqrt{n}} + \frac{1}{2} \sqrt{\frac{n-1}{n}} \left(\sqrt{1+\theta}  + \sqrt{1-\theta} \right)\EE[ |Z| ] \\
& \leq \frac{1}{\sqrt{n}} +  \frac{1}{2} \sqrt{\frac{2(n-1)}{\pi n}} \left(\sqrt{1+\theta}  + \sqrt{1-\theta} \right).
\end{align*}
Remarking that $\frac{\sqrt{1+\theta}  + \sqrt{1-\theta}}{2} \leq 1 - \frac{\theta^2}{8}$ then concludes the proof. 
\end{proof}

Let us now look at the behavior of the various terms appearing in Theorem~\ref{thm:main}. First, when $n \rightarrow \infty$, we have  $L_1 + N_1 + E_1 = \mathcal{O}\left(\frac{\log(n)}{\sqrt{n}}\right)$. Furthermore, since $\Sigma_1^- = \EE[\Sigma_1] = \frac{n-1}{n}$, $\Sigma_1 - \Sigma_1^- = \frac{n-1}{n} \theta R$ and 
\[
\forall i \in \{2, \dots, n-1\}, \Sigma_i = \Sigma_i^{-} = \left(1-\frac{i}{n}\right) (1 + \theta R),
\]
then 
\[
M_1 \leq \frac{1}{\EE[\Sigma_1]}\EE\left[  |\Sigma_1 - \EE[\Sigma_1]|  \left(|\xi_1| + \EE[|\xi_1|] \right) \right]   = \frac{2 \theta}{\sqrt{n}}
\]
and
\[
O_1 \leq \frac{\left\|\Sigma_1 - \EE[\Sigma_1]\right\|_2^2}{\EE[\Sigma_1]^{3/2}} = \sqrt{1 - \frac{1}{n}} \left\| \theta R  \right\|_2^2 = \theta^2 \sqrt{1 - \frac{1}{n}}. 
\]
The $O_p$ term thus gives the correct scaling with respect to $\theta$, showing this term is necessary.

Let us now compare our bound to Corollary 2.1 \cite{Merlevede} which involves the quantity $M'_1$ defined in \eqref{eq:Florence}. Since $\Sigma_i - \EE[\Sigma_i] = \left(1-\frac{i}{n}\right) \theta R$ for all $i \in \{1, \dots, n-1\}$, one has 
\begin{align*}
M'_1 &\geq \inf_{a > 0} a + \sum_{i=1}^{n-1}  \frac{\left\|\|\xi_i\|_2 (1-\frac{i}{n}) \theta R\right\|_1}{1- \frac{i}{n} + a^2} \\
& \geq \inf_{a > 0} a + \sum_{i=1}^{n-1} \frac{1}{\sqrt{n}} \frac{(1-\frac{i}{n}) \theta}{1- \frac{i}{n} + a^2} \\
& \geq \inf_{a > 0} a + \sum_{k=0}^{n-1} \frac{\theta k}{\sqrt{n}(k + n a^2)}.
\end{align*}
For $0 < a < 1$, we have 
\[
\sum_{k=0}^{n-1} \frac{\theta k}{\sqrt{n}(k + n a^2)} \geq \sum_{k=0}^{n-1} \frac{\theta k}{2 n^{3/2}} = \frac{\theta (n-1)}{4 \sqrt{n}}.
\]
On the other hand, for $a \geq 1$, we have 
\[
\sum_{k=0}^{n-1} \frac{\theta k}{\sqrt{n}(k + n a^2)} \geq \sum_{k=0}^{n-1} \frac{\theta k}{2 n^{3/2} a^2} = \frac{\theta n (n-1)}{4 n^{3/2} a^2}.
\]
Thus, optimizing for $a$ gives $a = C_\theta n^{1/6}$, where $C_\theta > 0$  and $M'_1 \geq C C_\theta n^{1/6}$. Thus, for all $\theta > 0$, $M'_1$ diverges when $n$ goes to infinity whereas $O_1$ remains bounded and $M_1$ converges to $0$.

\section{Transport cost for a smoothed random vector}
\label{sec:singlestep}

\begin{lemma}
\label{lem:singlestep}
Let $p \geq 1$ and $Z_1,Z_2 \sim \mathcal{N}(0,I_d)$ be independent random vectors. Let $X$ be a centered random vector and $\Sigma_Z$ be a random symmetric positive matrix such that $(X,\Sigma_Z)$ is independent of $Z_1, Z_2$. Suppose there exists a positive definite matrix $\bar{\Sigma}_Z$ such that $\Sigma_Z \geq \bar{\Sigma}_Z$ almost surely. Furthermore, assume that $\|\bar{\Sigma}_Z^{-1/2} X\|^2 \leq M$ for some $M > 0$. Let $\Sigma = \EE[X^{\otimes 2} + \Sigma_Z]$ and 
\[
\Delta \bar{V} = \bar{\Sigma}_Z^{-1/2}(\Sigma_Z - \EE[\Sigma_Z]) \bar{\Sigma}_Z^{-1/2}
\]
and suppose $\eta_p \|\Delta \bar{V}\| \leq \frac{1}{4}$ almost surely. Then,  
\begin{multline*}
W_p\left(X+\Sigma_Z^{1/2} Z_1, \Sigma^{1/2} Z_2\right) \leq C \frac{e^{ 2 \eta_p M}}{M}  \left\|\bar{\Sigma}_Z^{1/2}\right\|_{op} \left\| \EE\left[ (\bar{\Sigma}_Z^{-1/2} X)^{\otimes 2} \left(\|\bar{\Sigma}_Z^{-1/2} X\| +  \|\bar{\Sigma}_Z^{-1/2} X\|_{p}\right)\right] \right\| \\
+C e^{2 \eta_p M} \left(\eta_p + \sqrt{\frac{\eta_p} {M}} \right) \left\|\bar{\Sigma}_Z^{1/2}\right\|_{op} \left\| \|\Delta \bar{V}  \| \left(\| \bar{\Sigma}_Z^{-1/2} X\| +  \| \bar{\Sigma}_Z^{-1/2} X\|_p\right) \right\|_p \\
+  C \eta_p^{3/2} \left\|\bar{\Sigma}_Z^{1/2}\right\|_{op} \|\Delta \bar{V}\|_{2p}^2.
\end{multline*}
In particular, for $M = \frac{C}{p}$ and $r \in [0,1]$,  
\begin{multline*}
W_p\left(X+\Sigma_Z^{1/2} Z_1, \Sigma^{1/2} Z_2\right) \leq C p^{(1+r)/2}  \left\|\bar{\Sigma}_Z^{1/2}\right\|_{op} \left\| \EE\left[ (\bar{\Sigma}_Z^{-1/2} X)^{\otimes 2} \left(\|\bar{\Sigma}_Z^{-1/2} X\|^r +  \|\bar{\Sigma}_Z^{-1/2} X\|_{pr}^r\right)\right] \right\| \\
+C p^{(1+r)/2} \left\|\bar{\Sigma}_Z^{1/2}\right\|_{op} \left\| \|\Delta \bar{V}  \| \left(\| \bar{\Sigma}_Z^{-1/2} X\|^r +  \| \bar{\Sigma}_Z^{-1/2} X\|_{pr}^r\right) \right\|_p 
+  C p^{r+ 1/2} \left\|\bar{\Sigma}_Z^{1/2}\right\|_{op} \|\Delta \bar{V}\|_{(1+r)p}^{1+r}.
\end{multline*}
\end{lemma}

\begin{proof}
For any $t > 0$, let $F_t = e^{-t}(X + \Sigma_Z^{1/2} Z_1) + \sqrt{1-e^{-2t}} \Sigma^{1/2} Z_2$ and $\Sigma_t = e^{-2t} \Sigma_Z + (1-e^{-2t}) \Sigma$. By Lemma 5.1 \cite{fang2026}, we have
\begin{equation}
\label{eq:integral}
W_p\left(X+\Sigma_Z^{1/2} Z_1, \Sigma^{1/2} Z_2\right) \leq 2 \int_0^\infty \|\score_t\|_p \,dt,
\end{equation}
where $\score_t$ is the score function characterized by the identity:
\[
\EE[\score_t \test(F_t)] =  \EE\left[\left(e^{-t}(X + \Sigma_Z^{1/2} Z_1) - \frac{e^{-2t} \Sigma^{1/2} Z_2}{\sqrt{1-e^{-2t}}}\right) \test(F_t) \right],
\]
where $\test$ is any test function. 
Integrating by parts with respect to $Z_1$ and $Z_2$ yields 
\begin{align*}
\EE[\score_t \test(F_t)] & = \EE\left[e^{-t} X \test(F_t) -   e^{-2t}(\Sigma - \Sigma_Z)  \nabla \test(F_t) \right] \\
& = e^{-t} \EE\left[ X \test(F_t) -    ( e^{-t} \EE[X^{\otimes 2}] + \delta V_t) \nabla \test(F_t) \right],
\end{align*}
where $\delta V_t = e^{-t} ( \EE[\Sigma_Z] - \Sigma_Z)$.
Let $(X',\Sigma_Z')$ be an independent copy of $(X,\Sigma_Z)$ and $\tilde{F}_t = e^{-t}(X  + \Sigma_Z'^{1/2} Z_1) + \sqrt{1-e^{-2t}} \Sigma^{1/2} Z_2$. By definition of the Gaussian density, 
\[
\EE\left[ \left(X \test(F_t) -  \delta V_t \nabla \test(F_t)\right) \Psi(Z_1, \Sigma_Z, \Sigma_Z') \right] = \EE\left[ X \test(\tilde{F}_t) -    \delta V_t \nabla \test(\tilde{F}_t) \right]
\]
with
\[
\Psi(Z_1, \Sigma_Z, \Sigma_Z') = \sqrt{\frac{\det(\Sigma_Z)}{\det(\Sigma_Z')}}e^{-\frac{Z_1^T \left(\Sigma_Z^{1/2} \Sigma_Z'^{-1} \Sigma_Z^{1/2} - I_d \right) Z_1 }{2}}.
\]
Now, let 
\begin{itemize}
    \item $F'_t = e^{-t}(X'  + \Sigma_Z'^{1/2} Z_1) + \sqrt{1-e^{-2t}} \Sigma^{1/2} Z_2$;
    \item $D = e^{-t} (X - X')$;
    \item $\delta V'_t = e^{-t} ( \EE[\Sigma_Z] - \Sigma_Z')$;
    \item $\Delta \bar{V}' = \bar{\Sigma}_Z^{-1/2}(\Sigma_Z' - \EE[\Sigma_Z]) \bar{\Sigma}_Z^{-1/2}$.
\end{itemize}
We can use an infinite Taylor expansion (see Lemma 1 \cite{Bonis} for a rigorous justification) to obtain
\[
\EE\left[ X \test(\tilde{F}_t) -  \delta V_t \nabla \test(\tilde{F}_t) \right] = \sum_{k=0}^\infty \frac{1}{k!} \EE\left[ (X \otimes D^{\otimes k}) \nabla^k \test(F'_t) -    \delta V_t \otimes D^{\otimes k} \nabla^{k+1}\test(F'_t) \right]
\]
and, since $F'_t$ is independent of $(X, \Sigma_Z)$, 
\[
\EE\left[ X \test(\tilde{F}_t) -    \delta V_t \nabla \test(\tilde{F}_t) \right] = \sum_{k=0}^\infty \frac{1}{k!} \EE\left[ \EE_{X, \Sigma_Z}[X \otimes D^{\otimes k}] \nabla^k \test(F'_t) -    \EE_{X, \Sigma_Z}[\delta V_t \otimes D^{\otimes k}] \nabla^{k+1} \test(F'_t) \right].
\]
Then, by exchangeability of $(X, \Sigma_Z)$ and $(X', \Sigma_Z')$,
\[
\EE\left[ X \test(\tilde{F}_t) -    \delta V_t \nabla \test(\tilde{F}_t) \right] = \sum_{k=0}^\infty \frac{1}{k!} \EE\left[ \EE_{X', \Sigma_Z'}[X' \otimes (-D)^{\otimes k}] \nabla^k \test(F_t) -    \EE_{X', \Sigma_Z'}[\delta V_t'  \otimes (-D)^{\otimes k}] \nabla^{k+1} \test(F_t) \right].
\]
Therefore,
\begin{multline*}
\EE[\score_t \test(F_t)] = - e^{-2t} \EE[ \EE[X^{\otimes 2}] \nabla \test(F_t)] + e^{-t} \EE\left[ \left(X \test(F_t) -    \delta V_t \nabla \test(F_t)\right) (1-\Psi(Z_1, \Sigma_Z, \Sigma_Z')) \right] \\
+ \sum_{k=0}^\infty \frac{e^{-t}}{k!} \EE\left[ \EE_{X', \Sigma_Z'}[X' \otimes (-D)^{\otimes k}] \nabla^k \test(F_t) -    \EE_{X', \Sigma_Z'}[\delta V_t'  \otimes (-D)^{\otimes k}] \nabla^{k+1} \test(F_t) \right].
\end{multline*}
Since $\EE[X'] = \EE[\delta V_t'] = 0$ and $\EE_{X'}[X'\otimes(-D)] = e^{-t} \EE[X^{\otimes 2}]$, 
\begin{multline*}
\EE[\score_t \test(F_t)] = e^{-t} \EE\left[ \left(X \test(F_t) -    \delta V_t \nabla \test(F_t)\right) (1-\Psi(Z_1, \Sigma_Z, \Sigma_Z')) \right] \\
+ \sum_{k=1}^\infty \frac{e^{-t}}{(k+1)!} \EE\left[ \EE_{X', \Sigma_Z'}[X' \otimes (-D)^{\otimes k+1} - (k+1) \delta V_t'  \otimes (-D)^{\otimes k}] \nabla^{k+1} \test(F_t) \right].
\end{multline*}
Thus, integrating by parts with respect to $Z_2$ and 
$Z_t = \Sigma_t^{-1/2}\left(e^{-t}\Sigma_Z^{1/2} Z_1 + \sqrt{1-e^{-2t}} \Sigma^{1/2} Z_2\right)$
yields 
\begin{multline*}
\EE[\score_t \test(F_t)] = e^{-t} \EE\left[  \left(X -    \frac{\delta V_t \Sigma^{-1/2} Z_2}{\sqrt{1-e^{-2t}}}  \right) (1-\Psi(Z_1, \Sigma_Z, \Sigma_Z'))  \test(F_t) \right] \\
+ \sum_{k=1}^\infty \frac{e^{-t}}{(k+1)!} \EE\left[ \EE_{X', \Sigma_Z'}[X' \otimes (-\Sigma_t^{-1/2} D)^{\otimes k+1} - (k+1) \delta V_t' \Sigma_t^{-1/2} \otimes (-\Sigma_t^{-1/2} D)^{\otimes k}] H_{k+1}(Z_t)   \test(F_t) \right],
\end{multline*}
where $H_k$ is the $k$-th $d$-dimensional Hermite polynomial defined by
\[
\forall x \in \RR^d, H_k(x) = (-1)^k e^{\frac{\|x\|^2}{2}} \nabla^k e^{- \frac{\|x\|^2}{2}}.
\]
Since the previous identity holds for all test functions $\test$, we have shown that 
\begin{multline*}
\score_t = e^{-t} \EE\left[  \left(X -    \frac{\delta V_t \Sigma^{-1/2} Z_2}{\sqrt{1-e^{-2t}}}  \right) (1-\Psi(Z_1, \Sigma_Z, \Sigma_Z'))  \mid F_t \right] \\
+ \sum_{k=1}^\infty \frac{e^{-t}}{(k+1)!} \EE\left[ \EE_{X', \Sigma_Z'}[X' \otimes (- \Sigma_t^{-1/2} D)^{\otimes k+1} - (k+1) \delta V_t' \Sigma_t^{-1/2}  \otimes (-\Sigma_t^{-1/2} D)^{\otimes k}] H_{k+1}(Z_t)   \mid F_t \right]
\end{multline*}
and applying Jensen's inequality yields  
\begin{multline*}
\|\score_t\|_p \leq e^{-t} \left\|\left(X -    \frac{\delta V_t \Sigma^{-1/2} Z_2}{\sqrt{1-e^{-2t}}}  \right) (1-\Psi(Z_1, \Sigma_Z, \Sigma_Z'))\right\|_p \\
+ \left\|\sum_{k=2}^\infty \frac{e^{-t}}{k!}  \EE_{X', \Sigma_Z'}[X' \otimes (-\Sigma_t^{-1/2} D)^{\otimes k}]  H_{k}(Z_t) \right\|_p + \left\|\sum_{k=1}^\infty \frac{e^{-t}}{k!} \EE_{X', \Sigma_Z'}[\delta V_t' \Sigma_t^{-1/2}  \otimes (- \Sigma_t^{-1/2} D)^{\otimes k}] H_{k+1}(Z_t) \right\|_p.
\end{multline*}
By Lemma~3 \cite{Bonis} and the triangle inequality, 
\[
\left\|\sum_{k=2}^\infty \frac{1}{k!}  \EE_{X', \Sigma_Z'}[X' \otimes (-\Sigma_t^{-1/2} D)^{\otimes k}] H_{k}(Z_t) \right\|_p\leq \\
\left\|\left(\sum_{k=2}^\infty \frac{ \eta_p ^k}{k!}  \|\EE_{X', \Sigma_Z'}[X' \otimes (-\Sigma_t^{-1/2} D)^{\otimes k}]\|^2 \right)^{1/2} \right\|_{p}.
\]
Now, since $\|x \otimes y\| = \|y \otimes x\|$ and since $\EE[X'] = 0$, we have 
\begin{align*}
\left\|\EE_{X', \Sigma_Z'}[X' \otimes (-\Sigma_t^{-1/2} D)^{\otimes k}]\right\| & \leq  e^{-kt} \sum_{l=0}^{k}  \binom{k}{l}  \left\|\EE_{X', \Sigma_Z'}\left[X' \otimes (\Sigma_t^{-1/2} X')^{\otimes l} \otimes (-\Sigma_t^{-1/2} X)^{\otimes (k-l)}\right] \right\| \\
& \leq e^{-kt}  \sum_{l=0}^{k-1} \binom{k}{l+1} \left\|\EE_{X', \Sigma_Z'}\left[(X' \otimes \Sigma_t^{-1/2} X') \otimes  (\Sigma_t^{-1/2} X')^{\otimes l} \otimes  (-\Sigma_t^{-1/2} X)^{\otimes (k-1-l)}\right] \right\|.
\end{align*}
Furthermore, since $\Sigma_t \geq e^{-2t} \bar{\Sigma}_Z$ and $ e^{-t}\left( \left\|\bar{\Sigma}_Z^{-1/2}X \right\| + \left\|\bar{\Sigma}_Z^{-1/2}X'\right\|\right) \leq 2\sqrt{M}$, 
\begin{multline*}
 \left\|\EE_{X', \Sigma_Z'}[X' \otimes (-\Sigma_t^{-1/2} D)^{\otimes k} ]\right\|^2 \\
\leq 2^{2k} M^{k - 2} \left\|\bar{\Sigma}_Z^{1/2}\right\|_{op}^2 \left\|\EE_{X', \Sigma_Z'}\left[(\bar{\Sigma}_Z^{-1/2} X')^{\otimes 2} \left(\|\bar{\Sigma}_Z^{-1/2} X'\| +  \|\bar{\Sigma}_Z^{-1/2} X\|\right)\right]\right\|^2.
\end{multline*}
Therefore,
\begin{multline*}
\left\|\sum_{k=2}^\infty \frac{e^{-t}}{k!}  \EE_{X', \Sigma_Z'}[X' \otimes (-\Sigma_t^{-1/2}D)^{\otimes k}]  H_{k}(Z_t) \right\|_p \leq \\
\frac{e^{2 \eta_p M - t}}{M} \left\|\bar{\Sigma}_Z^{1/2}\right\|_{op} \left\|\EE_{X', \Sigma_Z'} \left[(\bar{\Sigma}_Z^{-1/2} X')^{\otimes 2} \left(\|\bar{\Sigma}_Z^{-1/2}X'\| +  \|\bar{\Sigma}_Z^{-1/2}X\|_{p}\right)\right]\right\|.
\end{multline*}
Similarly, letting $\Delta \bar{V}' = \bar{\Sigma}_Z^{-1/2}(\Sigma_Z' - \EE[\Sigma_Z]) \bar{\Sigma}_Z^{-1/2}$, we have 
\begin{multline*}
\left\|\sum_{k=1}^\infty \frac{e^{-t}}{k!} \EE_{X', \Sigma_Z'}[\delta V_t' \Sigma_t^{-1/2}  \otimes (-\Sigma_t^{-1/2} D)^{\otimes k}] H_{k+1}(Z_t) \right\|_p \leq \\
\left(\eta_p + \frac{1}{2} \sqrt{\frac{\eta_p}{M}} \right)e^{2 \eta_p M - t} \left\|\bar{\Sigma}_Z^{1/2}\right\|_{op} \left\|\EE_{X', \Sigma_Z'}\left[\|\Delta \bar{V}' \| \left(\|\bar{\Sigma}_Z^{-1/2}X'\| +  \|\bar{\Sigma}_Z^{-1/2} X\|_{p}\right)\right]\right\|.
\end{multline*}
Combining these estimates, we obtain 
\begin{multline*}
\|\score_t\|_p \leq e^{-t} \left\|\left(X -    \frac{\delta V_t \Sigma^{-1/2} Z_2}{\sqrt{1-e^{-2t}}}  \right) (1-\Psi(Z_1, \Sigma_Z, \Sigma_Z'))\right\|_p \\
+ e^{2 \eta_p M - t} \left\|\bar{\Sigma}_Z^{1/2}\right\|_{op} \left\|\EE_{X', \Sigma_Z'}\left[\left( \frac{(\bar{\Sigma}_Z^{-1/2} X')^{\otimes 2}}{M} + \left(\eta_p + \sqrt{\frac{\eta_p}{M}} \right)  \|\Delta \bar{V}'\|\right) \left(\|\bar{\Sigma}_Z^{-1/2} X'\| +  \|\bar{\Sigma}_Z^{-1/2} X\|_{p}\right)\right] \right\|,
\end{multline*}
where, for simplicity, $\|\EE[A + B]\| = \|\EE[A]\| + \|\EE[B]\|$ for a matrix $A$ and a scalar $B$.
Now, applying Lemma~\ref{lem:PhiBound} with $\Gamma = \Sigma_Z^{-1/2}(\Sigma_Z' - \Sigma_Z) \Sigma_Z^{-1/2}$ yields 
\begin{multline*}
\|\score_t\|_p \leq C \eta_p e^{-t} \left\|\bar{\Sigma}_Z^{1/2}\right\|_{op} \left\|\left(\left\|\bar{\Sigma}_Z^{-1/2} X\right\| +    \frac{e{-t} \sqrt{\eta_p}  \| \Delta \bar{V} \|}{\sqrt{1-e^{-2t}}}  \right) \|\Gamma\| \right\|_p \\
+ e^{2 \eta_p M - t} \left\|\bar{\Sigma}_Z^{1/2}\right\|_{op} \left\|\EE_{X', \Sigma_Z'}\left[\left( \frac{(\bar{\Sigma}_Z^{-1/2} X')^{\otimes 2}}{M} + \left(\eta_p + \sqrt{\frac{\eta_p}{M}}\right)\|\Delta \bar{V}'\|\right) \left(\|\bar{\Sigma}_Z^{-1/2} X'\| +  \|\bar{\Sigma}_Z^{-1/2} X\|_{p}\right)\right]\right\|.
\end{multline*}
Then, since 
\[
\|\Gamma\| \leq \left\|\bar{\Sigma}_Z^{-1/2}\left(\Sigma_Z' - \EE[\Sigma_Z'] -  (\Sigma_Z - \EE[\Sigma_Z'])\right) \bar{\Sigma}_Z^{-1/2} \right\| \leq \left\|\Delta \bar{V}\right\| + \left\|\Delta \bar{V}'\right\|,
\]
using the exchangeability of $(X, \Sigma_Z)$ and $(X', \Sigma_Z')$ gives 
\begin{multline*}
\|\score_t\|_p \leq e^{-t} \frac{e^{2 \eta_p M}}{M} \left\|\bar{\Sigma}_Z^{1/2}\right\|_{op} \left\|\EE_{X', \Sigma_Z'}\left[ (\bar{\Sigma}_Z^{-1/2} X')^{\otimes 2} \left(\|\bar{\Sigma}_Z^{-1/2} X'\| +  \|\bar{\Sigma}_Z^{-1/2} X\|_{p}\right)\right]\right\| \\
+C e^{-t} \left(\eta_p  + \left(\eta_p + \sqrt{\frac{\eta_p}{M}}\right)e^{2 \eta_p M} \right) \left\|\bar{\Sigma}_Z^{1/2}\right\|_{op} \left\|\|\Delta \bar{V} \| \left(\|\bar{\Sigma}_Z^{-1/2} X'\| +  \|\bar{\Sigma}_Z^{-1/2} X\|\right) \right\|_p \\
+  C e^{-2t} \frac{\eta_p^{3/2}}{\sqrt{1-e^{-2t}}} \left\|\bar{\Sigma}_Z^{1/2}\right\|_{op} \left\|\Delta \bar{V} \right\|_{2p}^2.
\end{multline*}
Finally, plugging this bound into Equation~\eqref{eq:integral} concludes the proof. 
\end{proof}

\section{Technical results}
\label{sec:lemmas}

\textbf{Proof of Corollary~\ref{cor:main}.}
We simply have to apply Theorem~\ref{thm:main} to $\sum_{i=1}^n \frac{\xi_i}{\sqrt{n}}$ and bound the various quantities involved. First, since the corresponding partial covariances $\Sigma_i= \left(1 - \frac{i}{n}\right) I_d$ are deterministic, we have $O_p = M_p = 0$. On the other hand, 
\begin{align*}
L_p & \leq \frac{1}{\sqrt{n}} \left( \sum_{i=1}^{n-1} \frac{p}{n-i} \EE\left[\| \xi_i\|^{p+2}  \right] \right)^{1/p} \\
& \leq \frac{p^{1/p} }{\sqrt{n}} \left(  \sum_{i=1}^{n-1} \frac{1}{n-i} \right)^{1/p}  \max_{i \in \{1 ,\dots, n-1\}} \EE[\|\xi_i\|^{p+2}]^{1/p} \\
& \leq \frac{C (p \log(n))^{1/p}}{\sqrt{n}}  \max_{i \in \{1 ,\dots, n-1\}} \EE[\|\xi_i\|^{p+2}]^{1/p}.
\end{align*}
Since $p^{1/p} \leq e^{1/e}$, we have 
\[
L_p \leq \frac{C \log(n)^{1/p}}{\sqrt{n}}  \max_{i \in \{1 ,\dots, n-1\}} \EE[\|\xi_i\|^{p+2}]^{1/p}.
\]
On the other hand, by Jensen's inequality, 
\begin{align*}
E_p & = \frac{\|\xi_n\|_p + \sqrt{pd}}{\sqrt{n}} \\
& = \frac{\|\xi_n\|_p + \sqrt{p} \|\xi_n\|_2}{\sqrt{n}} \\ 
& \leq \frac{1 + \sqrt{p}}{\sqrt{n}} \EE[\|\xi_n\|^{p+2}]^{1/p}
\end{align*}
so that 
\[
p L_p + E_p \leq \frac{C p \log(n)^{1/p}}{\sqrt{n}}  \max_{i \in \{1 ,\dots, n\}} \EE[\|\xi_i\|^{p+2}]^{1/p}.
\]
Similarly, 
\[
L'_p \leq C \sqrt{\frac{p \log(n)}{n}} \max_{i \in \{1, \dots, n-1\}} \left\|\EE[\|\xi_i\|^4 \mid \mathcal{F}_{i-1}]^{1/2}\right\|_p.
\]
We are thus left with bounding $N_p$. Since $\Sigma_i = \left(1 - \frac{i}{n}\right) I_d$ and $\EE[\xi_i^{\otimes 2} \mid \mathcal{F}_{i-1}] = I_d$, we have 
\begin{align*}
N_p & \leq \sum_{i=1}^{n-1}  \frac{\sqrt{p}}{\sqrt{n} (n-i)} \left\| \EE\left[\xi_i^{\otimes 2} (\|\xi_i\| + \EE[\|\xi_i\|^p\mid \mathcal{F}_{i-1}]^{1/p}) \mid \mathcal{F}_{i-1}\right]\right\|_p \\
& \leq \sqrt{\frac{p}{n}} \left(\sum_{i=1}^{n-1}  \frac{1}{n-i}\right) \max_{i \in \{1, \dots, n-1\}} \left\| \EE\left[\xi_i^{\otimes 2} (\|\xi_i\| + \EE[\|\xi_i\|^p\mid \mathcal{F}_{i-1}]^{1/p}) \mid \mathcal{F}_{i-1}\right]\right\|_p \\
& \leq \frac{C\sqrt{p}  \log(n) }{\sqrt{n}} \max_{i \in \{1, \dots, n-1\}} \left( \left\| \EE\left[\xi_i^{\otimes 2} \|\xi_i\| \mid \mathcal{F}_{i-1}\right]\right\|_p + \sqrt{d} \|\xi_i\|_p \right).
\end{align*}

\begin{lemma}
\label{lem:Wpgauss}
Let $Z \sim \mathcal{N}(0,I_d), \Sigma_1$ be a symmetric positive definite matrix and $\Sigma_2$ be a symmetric positive matrix. Then, for any $p \geq 1$,
\[
W_p(\Sigma_1^{1/2} Z, \Sigma_2^{1/2} Z) \leq \sqrt{\eta_p} \left\| \Sigma_1^{1/2} \left(I_d -  (\Sigma_1^{-1/2} \Sigma_2 \Sigma_1^{-1/2})^{1/2}\right) \right\|.
\]
Furthermore, 
\[
W_p(\Sigma_1^{1/2} Z, \Sigma_2^{1/2} Z) \leq \sqrt{\eta_p} \left\|\Sigma_1^{-1/2} (\Sigma_2 - \Sigma_1)\right\|.
\]
\end{lemma}

\begin{proof}
Following the approach used in \cite{Knott1984} (see the simple example on page 44), we take 
\[
\Gamma = (\Sigma_1^{-1/2} \Sigma_2 \Sigma_1^{-1/2})^{1/2},
\]
so that $\Sigma_2^{1/2} Z$ and $\Sigma_1^{1/2} \Gamma  Z$ follow the same law. Therefore, by definition of the Wasserstein distance, 
\[
W_p(\Sigma_1^{1/2} Z, \Sigma_2^{1/2} Z)^p \leq \EE\left[\| \Sigma_1^{1/2}  (I_d - \Gamma) Z\|^p\right]. 
\]
By Lemma 3 \cite{Bonis}, we have 
\[
\EE\left[\| \Sigma_1^{1/2}  (I_d - \Gamma) Z\|^p\right] \leq \eta_p^{p/2} \|  \Sigma_1^{1/2} (I_d - \Gamma)\|^{p},
\]
providing the first inequality of the lemma. 

Now, we have 
\begin{align*}
\Sigma_1^{1/2}  (I_d - \Gamma) &= \Sigma_1^{1/2}  (I_d - \Gamma)  (I_d + \Gamma)  (I_d + \Gamma)^{-1} \\
& = \Sigma_1^{1/2} (I_d - \Gamma^2) (I_d + \Gamma)^{-1} \\
& = (\Sigma_1 - \Sigma_2) \Sigma_1^{-1/2} (I_d + \Gamma)^{-1}
\end{align*}
and, since 
\[
I_d + \Gamma \geq I_d,
\]
we have 
\[
\|\Sigma_1^{1/2}  (I_d - \Gamma)\| \leq \| (\Sigma_1 - \Sigma_2) \Sigma_1^{-1/2} \| = \|\Sigma_1^{-1/2} (\Sigma_1 - \Sigma_2)  \|,
\]
concluding the proof.
\end{proof}

\begin{lemma}
\label{lem:PhiBound}
Let $p \geq 1$, $Z \sim \mathcal{N}(0,I_d)$, $\Gamma$ be a symmetric $d \times d$ matrix such that $\eta_p \|\Gamma\| \leq \frac{1}{2}$ and 
\[
\Psi_\Gamma(Z) = \det(I_d + \Gamma)^{-1/2} e^{\frac{Z^T \Gamma(I_d + \Gamma)^{-1} Z}{2}}.
\]
Then, 
\[
\EE[|1-\Psi_\Gamma(Z)|^p] \leq \left(\det(I_d - \eta_p^2 \Gamma^2)^{-1/2} - 1\right)^{p/2} \leq \left(\eta_p \|\Gamma\| \right)^p. 
\]
\end{lemma}

\begin{proof}
As in the proof of Lemma~3 \cite{Bonis}, we rely on the hypercontractivity properties of the Ornstein-Uhlenbeck semigroup to derive the result. First, by definition of the Gaussian density, we have, for any $q \in \{1,2\}$,  
\begin{align*}
\EE[|\Psi_\Gamma(Z)|^q] & = \det(I_d + \Gamma)^{-q/2} \int \frac{1}{(2\pi)^{d/2}} e^{\frac{z^T (q\Gamma(I_d + \Gamma)^{-1} - I_d) z}{2}} \, dz \\
& =  \det(I_d + \Gamma)^{-q/2} \det\left(I_d - q\Gamma(I_d + \Gamma)^{-1}\right)^{-1/2}.
\end{align*}
In particular, $\EE[\Psi_\Gamma(Z)] = 1$ and 
\begin{align*}
\EE[(1-\Psi_\Gamma(Z))^2] & = 1 - 2 \EE[\Psi_\Gamma(Z)] + \EE[\Psi_\Gamma(Z)^2]\\
&= \EE[\Psi_\Gamma(Z)^2] -1 \\
&=  \det(I_d + \Gamma)^{-1}\det\left((I_d - \Gamma)(I_d + \Gamma)^{-1} \right)^{-1/2} - 1 \\
& = \det\left((I_d - \Gamma)(I_d + \Gamma) \right)^{-1/2} - 1 \\
& = \det\left(I_d - \Gamma^2 \right)^{-1/2} - 1.
\end{align*}
Suppose $1 \leq p \leq 2$. Then, applying Jensen's inequality gives  
\[
\EE[|1-\Psi_\Gamma(Z)|^p] \leq \EE[(1-\Psi_\Gamma(Z))^2]^{p/2} = \left(\det\left(I_d - \Gamma^2 \right)^{-1/2} - 1\right)^{p/2}.
\]
Now, by definition of the determinant, letting $\lambda_1, \dots, \lambda_d$ denote the eigenvalues of $\Gamma$, we have 
\[
\det\left(I_d - \Gamma^2 \right)  = \Pi_{i=1}^d (1 - \lambda_i^2) \geq  1 - \sum_{i=1}^d \lambda_i^2 = 1 - \|\Gamma\|^2
\]
so that 
\[
\det\left(I_d - \Gamma^2 \right)^{-1/2} - 1 \leq (1 - \|\Gamma\|^2)^{-1/2} - 1.
\]
Since $\|\Gamma\|^2 \leq \frac{1}{2}$, we have
\[
\left(\det\left(I_d - \Gamma^2 \right)^{-1/2} - 1\right)^{p/2} \leq ((1 - \|\Gamma\|^2)^{-1/2} - 1)^{p/2} \leq \|\Gamma\|^p,
\]
thus proving the lemma for any $p \in [1,2]$. 

Now, let $Z' \sim \mathcal{N}(0,I_d)$ be independent of $Z$ and let $(P_t)_{t \geq 0}$ be the Ornstein-Uhlenbeck semigroup, defined for any test function $\test$ and $z \in \RR^d$ by
\[
P_t \test(z) = \EE[\test(e^{-t} z + \sqrt{1-e^{-2t}} Z')].
\]
Note that, by definition of the Gaussian density, $\Psi_\Gamma$ is characterized by the following identity
\[
\EE[\Psi_\Gamma(Z) \test(Z)] = \EE[\test(\tilde{Z})],
\]
where $\tilde{Z}$ is a centered Gaussian random vector with covariance $I_d + \Gamma$. Now, since $(P_t)_{t \geq 0}$ is reversible with respect to the Gaussian measure, 
\begin{align*}
\EE[P_t \Psi_\Gamma(Z) \test(Z)] & = \EE[\Psi_\Gamma(Z) P_t \test(Z)] \\
& = \EE[P_t \test(\tilde{Z})] \\
& = \EE[\test(Z_t)],
\end{align*}
where $Z_t$ is a Gaussian random vector with covariance $e^{-2t} (I_d + \Gamma) + (1-e^{-2t})I_d = I_d + e^{-2t} \Gamma$. Thus, we have 
\[
P_t \Psi_\Gamma = \Psi_{e^{-2t}\Gamma}.
\]
Let us now consider $p \geq 2$. By hypercontractivity of the semigroup $(P_t)_{t \geq 0}$ (see Theorem 5.2.3 \cite{Markov}), taking $t = \frac{1}{2} \log(p-1)$ so that $e^{2t} = p-1$, we have 
\[
\|1-\Psi_\Gamma\|_p^2 = \|P_t (1-\Psi_{e^{2t} \Gamma})\|_{p}^2 \leq \|1-\Psi_{e^{2t}\Gamma}\|_2^2 = \det(I_d - (p-1)^2 \Gamma^2)^{-1/2} - 1.
\]
Thus, as before,
\[
\EE[|1-\Psi_\Gamma(Z)|^p] \leq  \left((p-1)\|\Gamma\|\right)^p.
\]

\end{proof}

\bibliographystyle{plain}
\bibliography{biblio.bib}

\begin{thebibliography}{10}

\bibitem{Markov}
Dominique Bakry, Ivan Gentil, and Michel Ledoux.
\newblock {\em {Analysis and Geometry of Markov Diffusion operators}}.
\newblock Grundlehren der mathematischen Wissenschaften, Vol. 348. {Springer}, January 2014.

\bibitem{Bobkov}
Sergey~G. Bobkov.
\newblock Berry--esseen bounds and edgeworth expansions in the central limit theorem for transport distances.
\newblock {\em Probability Theory and Related Fields}, 170(1):229--262, Feb 2018.

\bibitem{Bonis}
Thomas Bonis.
\newblock Stein's method for normal approximation in wasserstein distances with application to the multivariate central limit theorem.
\newblock {\em Probability Theory and Related Fields}, 178(3):827--860, Dec 2020.

\bibitem{Bonis2}
Thomas Bonis.
\newblock {Improved rates of convergence for the multivariate Central Limit Theorem in Wasserstein distance}.
\newblock {\em Electronic Journal of Probability}, 29(none):1 -- 18, 2024.

\bibitem{Merlevede}
J{\'e}r{\^o}me Dedecker, Florence Merlev{\`e}de, and Emmanuel Rio.
\newblock {Rates of convergence in the central limit theorem for martingales in the non stationary setting}.
\newblock {\em Annales de l'Institut Henri Poincaré, Probabilités et Statistiques}, 58(2):945 -- 966, 2022.

\bibitem{fang2026}
Xiao Fang, Yuta Koike, and Zi-Yao Su.
\newblock Martingale central limit theorems in $p$-wasserstein distance, 2026.

\bibitem{Helland1982}
Inge~S. Helland.
\newblock Central limit theorems for martingales with discrete or continuous time.
\newblock {\em Scandinavian Journal of Statistics}, 9(2):79--94, June 1982.

\bibitem{Knott1984}
M.~Knott and C.~S. Smith.
\newblock On the optimal mapping of distributions.
\newblock {\em Journal of Optimization Theory and Applications}, 43(1):39--49, May 1984.

\bibitem{Ledoux2015}
Michel Ledoux, Ivan Nourdin, and Giovanni Peccati.
\newblock Stein's method, logarithmic sobolev and transport inequalities.
\newblock {\em Geometric and Functional Analysis}, 25(1):256--306, Feb 2015.

\bibitem{Rosenthal}
Iosif Pinelis.
\newblock Optimum bounds for the distributions of martingales in banach spaces.
\newblock {\em The Annals of Probability}, 22(4):1679--1706, 1994.

\bibitem{vonBahrEsseen}
Iosif Pinelis.
\newblock Multidimensional probability inequalities via spherical symmetry, 2022.

\bibitem{Rio}
Emmanuel Rio.
\newblock {Upper bounds for minimal distances in the central limit theorem}.
\newblock {\em Annales de l'Institut Henri Poincaré, Probabilités et Statistiques}, 45(3):802 -- 817, 2009.

\bibitem{Rio2011}
Emmanuel Rio.
\newblock Asymptotic constants for minimal distance in the central limit theorem.
\newblock {\em Electronic Communications in Probability}, 16:96--103, 2011.

\bibitem{Villani}
C{\'e}dric Villani.
\newblock {\em Optimal Transport: Old and New}, volume 338 of {\em Grundlehren der mathematischen Wissenschaften}.
\newblock Springer Berlin, Heidelberg, 2009.

\end{thebibliography}

\end{document}